\documentclass[11pt,reqno,oneside]{amsart}
\usepackage[T1]{fontenc}
\usepackage{lmodern,microtype,amssymb,mathtools}
\usepackage[a4paper,textwidth=6.22in,textheight=9.5in,centering,headheight=14pt,headsep=17pt,footskip=33pt]{geometry}
\usepackage{xcolor,fancyhdr}
\definecolor{ink}{RGB}{26,53,75}
\definecolor{refcol}{RGB}{16,82,99}

\newtheorem{theorem}{Theorem}[section]
\newtheorem{lemma}[theorem]{Lemma}
\newtheorem{proposition}[theorem]{Proposition}
\theoremstyle{remark}

\numberwithin{equation}{section}
\newcommand{\R}{\mathbb R}
\newcommand{\Sph}{\mathbb S^2}
\newcommand{\e}{\varepsilon}
\newcommand{\ess}{\sigma_{\mathrm{ess}}}
\newcommand{\Ho}{\mathcal H_-}
\newcommand{\Q}{\mathcal Q}
\newcommand{\curv}{\mathcal R}
\newcommand{\dd}{\,\mathrm d}
\newcommand{\dvol}{\,\mathrm dV_g}
\newcommand{\dif}{\mathrm d}
\newcommand{\doi}[2]{\href{https://doi.org/#1}{#2}}

\allowdisplaybreaks[1]
\title[Embedded eigenvalues in positively curved manifolds]{Embedded eigenvalues in positively curved manifolds}

\author{Bobo Hua}
\address{School of Mathematical Sciences, LMNS, Fudan University,
Shanghai 200433, China}
\email{bobohua@fudan.edu.cn}
\author{Lang Qin}
\address{School of Mathematical Sciences, Fudan University,
Shanghai 200433, China}
\email{lqin22@m.fudan.edu.cn}

\date{}

\begin{document}
\begin{abstract}
Yau conjectured that the Laplacian on a complete noncompact manifold with nonnegative sectional curvature has no point spectrum. We construct a counterexample which admits embedded eigenvalues.

\end{abstract}
\maketitle


\section{Introduction}

The spectral theory on noncompact Riemannian manifolds is important in geometric analysis and partial differential equations.
Yau raised the question on the existence of positive \(L^2\) eigenvalues in
\cite{Y87}, see \cite[Chapter VIII]{SY} and \cite{CL,M}. Yau's conjecture for manifolds with nonnegative sectional
curvature consists of two parts: the spectrum is \([0,\infty)\) and there
are no \(L^2\) eigenfunctions. %
 We use \(L=-\Delta_g\ge0\) on functions. The first assertion holds
under the weaker assumption of nonnegative Ricci curvature,
by Wang \cite{W}. For manifolds with a pole, Li \cite{Li} had already
shown that the essential spectrum is \([0,\infty)\) under the same
Ricci bound. 
For the second assertion, Donnelly \cite{Donnelly08} provided a negative answer in the setting of manifolds with nonnegative Ricci curvature. However, Yau's conjecture under nonnegative sectional curvature remains open. 

In this paper, we construct a manifold with nonnegative sectional curvature whose Laplacian has embedded eigenvalues, disproving Yau's conjecture.

\subsection*{The metrics}
In spherical coordinates \((r,\theta,\varphi)\) of $\R^3$, with \(\theta\)
measured from the positive \(z\)-axis, set
\[
 F=(1+r^2)^{-1/2},\qquad a=rF,\qquad t=\e(1-F).
\]
For \(0<\e<1/10\) and \(0\le\tau\le\e\), put
\(p_\tau(\theta)=\sin\theta\,(1+\tau\sin^2\theta)\) and define
\begin{equation}\label{eq:metric}
 h_\tau=\dif\theta^2+p_\tau^2\dif\varphi^2,\qquad
 g_\e=\dif r^2+a^2h_{t(r)} .
\end{equation}
The induced metrics \(a^2h_t\) on the spheres \(r=\mathrm{const}\)
converge to \(h_\e\). Denote by \(\mu\) the first Dirichlet eigenvalue
of the northern hemisphere of \((\Sph,h_\e)\).

At \(\e=0\) the same formula gives a rotationally symmetric metric \(g_0\)
with positive radial sectional curvature. Escobar \cite{E} proved that such a metric has
no positive eigenvalues, see also Donnelly and Garofalo
\cite{DG}. A function of zero energy must be constant, and the volume
is infinite. Thus \(g_0\) has empty point spectrum. Our examples are
arbitrarily close to it in the sense that
\(g_0\le g_\e\le (1+\e)^2g_0\).

The reflection \(J(x_1,x_2,z)=(x_1,x_2,-z)\) is an isometry of
\(g_\e\). Write \(L_-\) for the restriction of \(L\) to
\(\Ho=\{u\in L^2(\R^3,g_\e):u\circ J=-u\}\).
We denote by \(\ess\) the spectrum with the isolated eigenvalues of
finite multiplicity removed.

\begin{theorem}\label{thm:main}
For \(0<\e<1/10\), the metric \(g_\e\) extends smoothly to a complete
metric on \(\R^3\) with a pole at the origin. At distance \(r\) from
the origin, every two-plane \(\Pi\) satisfies
\begin{equation}\label{eq:bound}
 \sec_{g_\e}(\Pi)\ \ge\
 (1-10\e)\,(1+r^2)^{-2}.
\end{equation}
The essential spectra are
\[
 \ess(L)=[0,\infty),\qquad \ess(L_-)=[\mu,\infty).
\]
The spectrum of \(L_-\) below \(\mu\) consists of infinitely many
eigenvalues of finite multiplicity. Listed without repetition, they satisfy
\[
 2<\lambda_1<\lambda_2<\cdots\nearrow\mu\le
 2+\frac{4\e}{5+2\e}.
\]
Each \(\lambda_j\) is an embedded eigenvalue of \(L\).
\end{theorem}

The proof of the theorem is as follows.
Passing from \(g_0\) to \(g_\e\) lengthens the parallels on each
geodesic sphere and leaves the meridians unchanged. One can see the
loss of roundness from the Gauss curvature \(-p_\tau''/p_\tau\) of
\(h_\tau\), which equals \(1-6\tau\) at the poles and \((1+3\tau)/(1+\tau)\) at
the equator.

Choose the first odd eigenfunction of the limiting sphere to be
positive in the north. It increases from zero at the equator to its
maximum at the north pole. The parallels of \(h_t\) are shorter
than those of \(h_\e\), with the largest relative difference at the
equator. This lowers the Rayleigh quotient of the limiting eigenfunction.
In Lemma~\ref{lem:shift} we compute the change in the angular energy
relative to \(\mu\) exactly. It is a negative multiple of
\(\e-t=\e F\), of order \(r^{-1}\). The overall contraction of
the sphere contributes a positive term of order \(1-a^2=F^2\).
On \(R<r<2R\) this term and the radial energy of a cutoff
\(\chi(r/R)\) each contribute \(O(R^{-2})\) to the Rayleigh
quotient. The negative term of order \(R^{-1}\) therefore puts
the quotient below \(\mu\) on every sufficiently distant annulus
of this form.

Evans, Levitin and Vassiliev \cite{ELV} used reflection symmetry
to construct trapped modes in waveguides. Christiansen and Datchev
\cite{CD} used the same principle on surfaces with cylindrical ends.
In our setting the deformation must also preserve positive curvature. Escobar and Freire \cite{EF} proved absence results
for manifolds with a pole under additional radial curvature bounds. See the result by Liu \cite{Liu} with
the bound \(0\le K_{\rm rad}\le\delta_n/(1+r^2)\) for sufficiently
small \(\delta_n\).

\section{Positive sectional curvature}\label{sec:geom}

Write \(X=(x_1,x_2,z)\), \(\rho^2=x_1^2+x_2^2\) and
\(\omega=x_1\dif x_2-x_2\dif x_1\).
Since \(t=r^2D\) with \(D=\e F^2/(1+F)\), we have
\(t\sin^2\theta=D\rho^2\). Using \(\omega=\rho^2\dif\varphi\)
in \eqref{eq:metric} gives
\[
 g_\e=F^2\bigl(|\dif X|^2+(X\cdot\dif X)^2+
                (2D+D^2\rho^2)\omega^2\bigr).
\]
This formula gives a smooth positive definite metric on all of
\(\R^3\), Euclidean at \(X=0\). The length of a curve from \(0\) to
\(X\) is at least \(r=|X|\), with equality on the radial segment.
Thus closed balls about the origin are compact and the metric is
complete. The radial rays are unit speed geodesics, so the exponential
map at the origin is the identity in these Cartesian coordinates.

\subsection*{The curvature operator}
Set \(s=\sin\theta\), \(c=\cos\theta\), \(P=1+ts^2\) and \(b=asP\).
Off the rotation axis the metric is a warped product
\(g_B+b^2\dif\varphi^2\), where \(g_B=\dif r^2+a^2\dif\theta^2\).
Use the orthonormal frame
\(e_1=\partial_r,\ e_2=a^{-1}\partial_\theta,\ e_3=b^{-1}\partial_\varphi\).
In the bivector order \(12,13,23\), the curvature operator is
\begin{equation}\label{eq:block}
 \curv=\begin{pmatrix}-a''/a&0&0\\0&A&B\\0&B&G\end{pmatrix},
 \qquad
 \begin{pmatrix}A&B\\B&G\end{pmatrix}
 =-\frac1b\begin{pmatrix}
 b_{rr}&\partial_r(b_\theta/a)\\
 \partial_r(b_\theta/a)&b_{\theta\theta}/a^2+(a'/a)b_r
 \end{pmatrix}.
\end{equation}
Indeed, for horizontal lifts \(U,V\), the derivative \(\nabla_UV\)
is the lift of the base derivative, and
\[
 \nabla_Ue_3=0,\qquad \nabla_{e_3}U=U(\log b)e_3,\qquad
 \nabla_{e_3}e_3=-\nabla_B\log b .
\]
Thus \(R(U,V)e_3=0\) and
\(\langle R(U,e_3)e_3,V\rangle=-\nabla_B^2 b(U,V)/b\).
Computing this Hessian in \(e_1,e_2\) gives \eqref{eq:block}.

\subsection*{Estimating the mixed term}
The identities
\(F'=-aF^2,\ a'=F^3,\ t'=\e aF^2\) give
\[
 -a''/a=3F^4,\qquad t''+2(a'/a)t'=\e F^3(3F^2-2a^2).
\]
For the last entry of \eqref{eq:block} it is useful to keep the
round part separate. Since \(p_t=s+ts^3\),
\[
 -\frac{(p_t)_{\theta\theta}}{p_t}
   =1+\frac{t}{P}(8s^2-6),\qquad
 G=\frac{1-(a')^2}{a^2}+\frac{t(8s^2-6)}{a^2P}
       -\frac{a't's^2}{aP}.
\]
Now \(a^2=1-F^2\) and \(t/a^2=\e/(1+F)\). Substitution gives
\begin{align*}
 A&=3F^4+\frac{\e s^2}{P}F^3(2a^2-3F^2)
                   \ge (3-3\e)F^4,\\
 B&=-\frac{3\e}{P}F^2sc,\qquad |B|\le3\e F^2,\\
 G&=1+F^2+F^4+\frac{\e}{P}
       \left(\frac{8s^2-6}{1+F}-F^5s^2\right)\ge 1-7\e .
\end{align*}
The factor \(F^2\) in \(B\) is the square root of the decay factor
in the lower bound for \(A\). Thus
\(2F^2|X_1X_2|\le F^4X_1^2+X_2^2\) gives
\[
 AX_1^2+2BX_1X_2+GX_2^2
 \ge (3-6\e)F^4X_1^2+(1-10\e)X_2^2 .
\]
Together with \(-a''/a=3F^4\), this bounds \(\curv\) below by
\((1-10\e)F^4\) times the identity. Since the metric is smooth, the operator inequality extends
by continuity across the axis and the origin, proving \eqref{eq:bound}.

\section{The threshold in the odd subspace}\label{sec:threshold}

On the complete manifold \((\R^3,g)\), \(g=g_\e\), the
self-adjoint Laplacian \(L\) has closed quadratic form
\(\Q[u]=\int_{\R^3}|\nabla u|^2\dvol\) on \(H^1(\R^3,g)\). The isometry \(J\) preserves the form and its domain.
For \(u=(L+1)^{-1}f\), the function \(u\circ J\) therefore solves
the same variational equation with datum \(f\circ J\). Uniqueness
shows that the odd projection \(u\mapsto(u-u\circ J)/2\) commutes
with the resolvent. Hence \(\Ho\) reduces \(L\) and the form domain
of \(L_-\) is \(H^1\cap\Ho\).

\subsection*{The angular problem}
Use the height \(x=\cos\theta\) on the unit sphere. Write
\[
 S=1-x^2,\qquad P_\tau=1+\tau S,\qquad
 h_\tau=S^{-1}\dif x^2+S P_\tau^2\dif\varphi^2 .
\]
Thus \(P_t=P\) and \(\dif V_g=a^2P_t\dif r\dd x\dd\varphi\).
At either pole \(p_\tau\) is odd in the distance from the pole
with derivative one at zero, so \(h_\tau\) is smooth there.
For \(w\in H^1(\Sph)\) denote its energy and squared norm by
\[
 E_\tau[w]=\int_{\Sph}\left(S P_\tau|w_x|^2+
       \frac{|w_\varphi|^2}{S P_\tau}\right)\dd x\dd\varphi,\qquad
 N_\tau[w]=\int_{\Sph}P_\tau|w|^2\dd x\dd\varphi .
\]
The factor \(a^2\) in the volume cancels the inverse metric factor
\(a^{-2}\) in the angular energy. Consequently
\begin{equation}\label{eq:form}
 \Q[u]=\int_0^\infty\bigl(a^2N_t[\partial_r u]+E_t[u]\bigr)\dd r,
 \qquad \|u\|^2=\int_0^\infty a^2N_t[u]\dd r ,
\end{equation}
where the angular forms act on the slice at \(r\). These formulas
extend from smooth compactly supported functions by density.

Let \(A_\tau=-\Delta_{h_\tau}\) and let \(\mu_\tau\) be the first
Dirichlet eigenvalue on \(x>0\), so that \(\mu_\e=\mu\).
An odd \(H^1\) function has zero trace on the equator. Conversely,
odd extension doubles both the Dirichlet energy and the squared norm.
Thus \(\mu_\tau\) is the lowest odd eigenvalue of \(A_\tau\).
The positive first eigenfunction on the hemisphere depends only on
\(x\), by simplicity and rotation invariance. Its odd extension solves
the equation weakly on the sphere, as one sees by splitting a test
function into its even and odd parts. Elliptic regularity gives a
smooth eigenfunction on the whole sphere.

On functions of \(x\) alone, primes denoting \(x\)-derivatives, we have
\begin{equation}\label{eq:angular}
 A_\tau w=-P_\tau^{-1}(S P_\tau w')',\qquad
 (A_\tau-2)x=\frac{2\tau S}{P_\tau}\,x .
\end{equation}
Both \(x\) and the positive first eigenfunction vanish at \(x=0\).
Pairing the second identity with that eigenfunction gives
\(\mu_\tau\ge2\), strictly for \(\tau>0\). Testing with \(x\) gives
the upper bound
\begin{equation}\label{eq:mu}
 2\le\mu_\tau\le
 \frac{\int_0^1 S P_\tau\dd x}{\int_0^1 x^2P_\tau\dd x}
 =2+\frac{4\tau}{5+2\tau}.
\end{equation}
In particular, by \eqref{eq:form} and \(a<1\), every nonzero
\(u\in H^1\cap\Ho\) satisfies
\begin{equation}\label{eq:two}
 \Q[u]\ge\int_{\R^3}2a^{-2}|u|^2\dvol>2\|u\|^2 .
\end{equation}

\begin{lemma}\label{lem:lower}
For every \(\lambda<\mu\), the spectral projection
\(\mathbf1_{(-\infty,\lambda]}(L_-)\) has finite rank.
\end{lemma}
\begin{proof}
The ratio of the angular densities satisfies
\[
  1-\e F(R)\le \frac{P_t}{P_\e}
       =1-\e F\frac{S}{P_\e}\le1\qquad (r>R).
\]
In \(E_t\) the coefficient of \(|w_x|^2\) changes by this ratio
and that of \(|w_\varphi|^2\) by its reciprocal. Thus for odd \(w\),
\[
 E_t[w]\ge(1-\e F(R))E_\e[w]
        \ge (1-\e F(R))\mu\,a^2N_t[w],
\]
where \(a^2P_t\le P_\e\). Integration in \(r\) gives
\begin{equation}\label{eq:exterior}
 \int_{r>R}|\nabla u|^2\dvol
 \ge (1-\e F(R))\mu\int_{r>R}|u|^2\dvol .
\end{equation}
Only angular derivatives were used, so this holds for every odd
exterior \(H^1\) function with arbitrary trace at \(r=R\).

Choose \(R\) so that \((1-\e F(R))\mu>\lambda\).
An orthonormal sequence in the range of the projection would satisfy
\(\Q[u_j]\le\lambda\) and converge weakly to zero in \(L^2\).
The bound on \(\Q[u_j]\) and compactness of
\(H^1(B_R)\hookrightarrow L^2(B_R)\) give a subsequence converging to
zero in \(L^2(B_R)\). Its exterior mass tends to one. This contradicts
\eqref{eq:exterior}.
\end{proof}

\section{Accumulation of embedded eigenvalues}\label{sec:acc}

Let \(v\) be the positive first Dirichlet eigenfunction of the
limiting hemisphere, extended oddly across the equator. We use this
fixed angular function on every geodesic sphere. For a radial
factor \(f\), the radial derivative of \(fv\) is then just \(f'v\).

\begin{lemma}\label{lem:shift}
Put \(M_\tau=\int_0^1P_\tau v^2\dd x\). For \(0\le\tau\le\e\),
\begin{equation}\label{eq:shift}
 \int_0^1 S P_\tau(v')^2\dd x-\mu M_\tau=(\tau-\e)C,\qquad
 C=2\int_0^1\frac{xS}{P_\e}vv'\dd x>0 .
\end{equation}
\end{lemma}
\begin{proof}
The flux \(S P_\e v'\) vanishes at \(x=1\) by smoothness at the pole.
Integrating \(-(S P_\e v')'=\mu P_\e v\) from \(x\) to \(1\) gives
\[
 S P_\e v'(x)=\mu\int_x^1P_\e(y)v(y)\dd y>0 \qquad (0<x<1).
\]
Since \(S=(1-x)(1+x)\) and \(1\le P_\e\le1+\e\), we have
\(0<v'(x)\le\mu(1+\e)\|v\|_\infty/(1+x)\) for \(0<x<1\).
As \(v'\) is even, this bounds \(v'\) near both poles. To compare \(A_\tau\) with \(A_\e\),
write \(S P_\tau v'=(P_\tau/P_\e)S P_\e v'\) in \eqref{eq:angular}.
The equation for \(v\) cancels the derivative of the flux, leaving
\begin{equation}\label{eq:drift}
 P_\tau(A_\tau-\mu)v
 =-\left(\frac{P_\tau}{P_\e}\right)'S P_\e v'
 =2(\tau-\e)\frac{xS}{P_\e}v'.
\end{equation}
Multiplication by \(v\) and integration over \(0<x<1\) give
\eqref{eq:shift}. The boundary terms vanish since \(v(0)=0\)
and \(S(1)=0\).
\end{proof}

\begin{proposition}\label{prop:infinite}
The eigenvalues of \(L_-\) below \(\mu\) form an infinite sequence
in \((2,\mu)\). They have finite multiplicity in \(\Ho\) and
accumulate only at \(\mu\).
\end{proposition}
\begin{proof}
For \(u=f(r)v(x)\), \(f\in C_c^\infty(0,\infty)\), the angular
contribution to the shifted form on one hemisphere, after integration
in \(\varphi\) and division by \(2\pi\), is
\[
 \int_0^1 S P_t(v')^2\dd x-\mu a^2M_t
   =(t-\e)C+\mu(1-a^2)M_t .
\]
Substituting \(t-\e=-\e F\) and \(1-a^2=F^2\) into
\eqref{eq:form} and adding the two hemispheres gives
\begin{equation}\label{eq:key}
 \frac{\Q[u]-\mu\|u\|^2}{4\pi}
 =\int_0^\infty
 \left[a^2M_t|f'|^2+\bigl(\mu F^2M_t-\e CF\bigr)|f|^2\right]\dd r .
\end{equation}

Fix a nonzero \(\chi\in C_c^\infty(1,2)\) and put \(f_R(r)=\chi(r/R)\).
Since \(M_t\le M_\e\), the two positive terms in \eqref{eq:key}
contribute \(O(R^{-1})\) in total. In the negative term, the change
of variables \(r=Ry\) gives
\[
 \int_0^\infty F|f_R|^2\dd r
 =\int_1^2\frac{|\chi(y)|^2}{\sqrt{y^2+R^{-2}}}\dd y
 \longrightarrow \int_1^2\frac{|\chi(y)|^2}{y}\dd y>0 .
\]
Thus the shifted form is negative on \(f_Rv\) for all large \(R\).
Choose \(R_j=3^jR_0\) with \(R_0\) sufficiently large. Disjoint
supports make all cross terms vanish, so the shifted form is negative
definite on the span of any \(N\) of the functions \(f_{R_j}v\).
By min--max \cite[Theorem~4.12(i)]{T}, the spectral subspace of \(L_-\)
below \(\mu\) has dimension at least \(N\). Lemma~\ref{lem:lower}
gives finite rank below each fixed \(\lambda<\mu\), so there must be
infinitely many distinct eigenvalues tending to \(\mu\).
Equation~\eqref{eq:two} places all of them above \(2\).
\end{proof}

We are ready to prove the main result.
\begin{proof}[Proof of Theorem~\ref{thm:main}]
The constant angular function and \(v\) give Weyl sequences for the
two half-lines in the theorem. Take \((w,\gamma)=(1,0)\) or
\((v,\mu)\), and let \(\psi_R=f_R e^{ikr}\) with \(k\ge0\).
Using the density \(a^2P_t\), we obtain
\begin{equation}\label{eq:weyl}
 \begin{split}
 (L-k^2-\gamma)(\psi_R w)
   &=(-\psi_R''-k^2\psi_R-D_r\psi_R')w
         +\psi_R(a^{-2}A_t-\gamma)w,\\
 D_r&=2a'/a+t'S/P_t .
 \end{split}
\end{equation}
On \(R<r<2R\), \(D_r=O(R^{-2})\) and
\(\psi_R''+k^2\psi_R=e^{ikr}(f_R''+2ikf_R')=O_k(R^{-1})\).
The angular term vanishes for \(w=1\). For \(w=v\) it is uniformly
\(O(R^{-1})\) by \eqref{eq:drift}, since \(t-\e=-\e F\) and
\(a^{-2}=1+r^{-2}\). The norm of the residual is therefore
\(O_k(R^{-1/2})\), while \(\|\psi_Rw\|\asymp R^{1/2}\).
After normalization the functions converge weakly to zero as their
supports escape to infinity. In the second case they are odd.

Weyl's criterion \cite[Lemma~6.17]{T} yields \(k^2\in\ess(L)\) and
\(\mu+k^2\in\ess(L_-)\). Nonnegativity and Lemma~\ref{lem:lower}
give the reverse inclusions. Since \(\Ho\) reduces \(L\), the
eigenfunctions in Proposition~\ref{prop:infinite} are \(L^2\)
eigenfunctions of \(L\), smooth by elliptic regularity.
Their eigenvalues are discrete for \(L_-\) and embedded in
\(\ess(L)=[0,\infty)\) for the full operator.
\end{proof}

\par\medskip
\noindent\textbf{Acknowledgements.}
B. Hua is supported by NSFC grant no.~12371056. We thank Zhiqin Lu for helpful discussions and suggestions on the problem.

\par\medskip
\noindent\textbf{Statement of AI Use.}
ChatGPT (OpenAI) was used under the direction of the authors to assist with exploring relevant research topics, English-language editing, and LaTeX formatting. The authors developed the mathematical ideas and results and take full responsibility for the content of the manuscript.

\bibliographystyle{plain}
\bibliography{Positive_curvature}

\end{document}